\documentclass[11pt,a4paper]{article}

\usepackage[T1]{fontenc}
\usepackage[utf8]{inputenc}
\usepackage{lmodern}
\usepackage[margin=2.5cm]{geometry}
\usepackage{amsmath,amssymb,amsthm,mathtools}
\usepackage{graphicx}
\usepackage{booktabs}
\usepackage{array}
\usepackage{enumitem}
\usepackage{tikz}
\usetikzlibrary{arrows.meta}
\usepackage[authoryear,round]{natbib}
\usepackage[hidelinks]{hyperref}
\usepackage{url}
\newcommand{\doi}[1]{\url{https://doi.org/#1}}

\newtheorem{theorem}{Theorem}[section]
\newtheorem{lemma}[theorem]{Lemma}
\newtheorem{proposition}[theorem]{Proposition}
\theoremstyle{definition}
\newtheorem{definition}[theorem]{Definition}
\newtheorem{assumption}[theorem]{Assumption}
\theoremstyle{remark}
\newtheorem{remark}[theorem]{Remark}

\newcommand{\R}{\mathbb{R}}
\newcommand{\rs}{\rho_*}
\newcommand{\T}{\mathcal{T}}
\newcommand{\A}{\mathcal{A}}
\newcommand{\Ent}{\mathcal{E}}
\newcommand{\X}{\mathcal{X}}
\newcommand{\K}{\mathcal{K}}
\newcommand{\Mass}{\mathfrak{M}}
\newcommand{\sgn}{\operatorname{sgn}}
\newcommand{\logit}{\operatorname{logit}}
\newcommand{\route}{\mathrm{route}}
\newcommand{\adm}{\mathrm{adm}}
\newcommand{\rej}{\mathrm{rej}}
\newcommand{\cpl}{\mathrm{cpl}}
\newcommand{\ex}{\mathrm{ex}}

\title{Mathematical Analysis of Tourist Circulation and Souvenir Purchasing:\\
A Network Formulation of the Hughes Model\\ Applied to Central Matsuyama}
\author{Hono Shimizu\thanks{Faculty of Business Administration, Matsuyama University, Matsuyama, Ehime, Japan.}
\and Yuya Dan\thanks{Faculty of Informatics, Matsuyama University, Matsuyama, Ehime, Japan.}}
\date{}

\begin{document}
\maketitle

\begin{abstract}
The Hughes model describes crowd motion along evacuation routes by coupling a conservation law for the pedestrian density with an eikonal equation whose running cost depends on the density.
We study, from a mathematical viewpoint, the circulation of tourists who visit several attractions, buy souvenirs, and return to a railway station.
We first review the state of the art on existence and uniqueness for the one-dimensional Hughes model and observe that uniqueness for the general initial value problem remains open.
Since not even existence is known in general for the two-dimensional model, we impose a network structure on the essentially two-dimensional motion of tourists and thereby reduce the problem to an essentially one-dimensional one.
On a finite graph we construct a discrete model with destination- and stage-specific populations, logit destination choice, dwelling compartments, capacity-limited admission and capacity projection at merging nodes, and we prove that each time step is uniquely defined, preserves the invariant region $0\le\rho\le\rho_*$, and conserves mass; on a path graph the scheme reduces to the monotone upwind scheme for a scalar conservation law.
Simulations on the pedestrian network of central Matsuyama, Japan, are used to examine the spatial distribution of purchases and the effect of the congestion-avoidance coefficient $\alpha$.
Increasing $\alpha$ from $0$ to $6$ lowers the peak occupancy by about $11\%$, while expected purchases decrease by $7.9\%$ and expected revenue by $7.3\%$.
We also show that the results depend on how routes are subdivided into cells, and remove this dependence by an edge-length correction.
Finally, we list open mathematical problems.
\end{abstract}



\section{Introduction}

\subsection{Background}

\citet{Hughes2002} proposed a fluid model of crowds in which every pedestrian observes the current congestion and walks in the direction that minimizes the remaining cost to the exit.
The model couples a scalar conservation law for the density $\rho$ with an eikonal equation for a potential $\phi$ whose right-hand side is a density-dependent cost, and the velocity field is given by the direction of steepest descent of $\phi$.
The density modifies the cost, the cost modifies the potential, the potential modifies the direction of motion, and the conservation law updates the density.
Because of this nonlocal feedback the model has been called a ``thinking fluid'' \citep{Hughes2003}; in contrast to the Lighthill--Whitham--Richards (LWR) equation \citep{LighthillWhitham1955,Richards1956}, it is both attractive as a model and difficult to analyse \citep{Amadori2023survey}.

Congestion also matters for tourist circulation, but it acts differently than in evacuation.
Tourists arrive at a station, visit several attractions in some order, stay at each of them for a while, buy souvenirs along the way, and finally return to a station.
Congestion simultaneously affects three decisions: which route to take, which attraction to visit next, and whether to buy souvenirs.
Matsuyama City in Ehime Prefecture, Japan, has Dogo Onsen, Matsuyama Castle, the Okaido and Gintengai shopping arcades, Ishiteji Temple and several museums, all within walking distance of three stations.
According to the city's estimates for 2025 \citep{Matsuyama2026}, there were approximately $6{,}358{,}400$ tourists, tourist expenditure was approximately $81.3$ billion yen, and the number of visits to the main facilities was approximately $3{,}636{,}200$.
Facility visits are, however, counted per visit (a tourist who visits three facilities is counted three times) and carry no information on the circulation itself.
We therefore aim to construct a model that links congestion, routes, destination choice and purchasing, and to clarify its mathematical structure.

\subsection{Why a network structure}

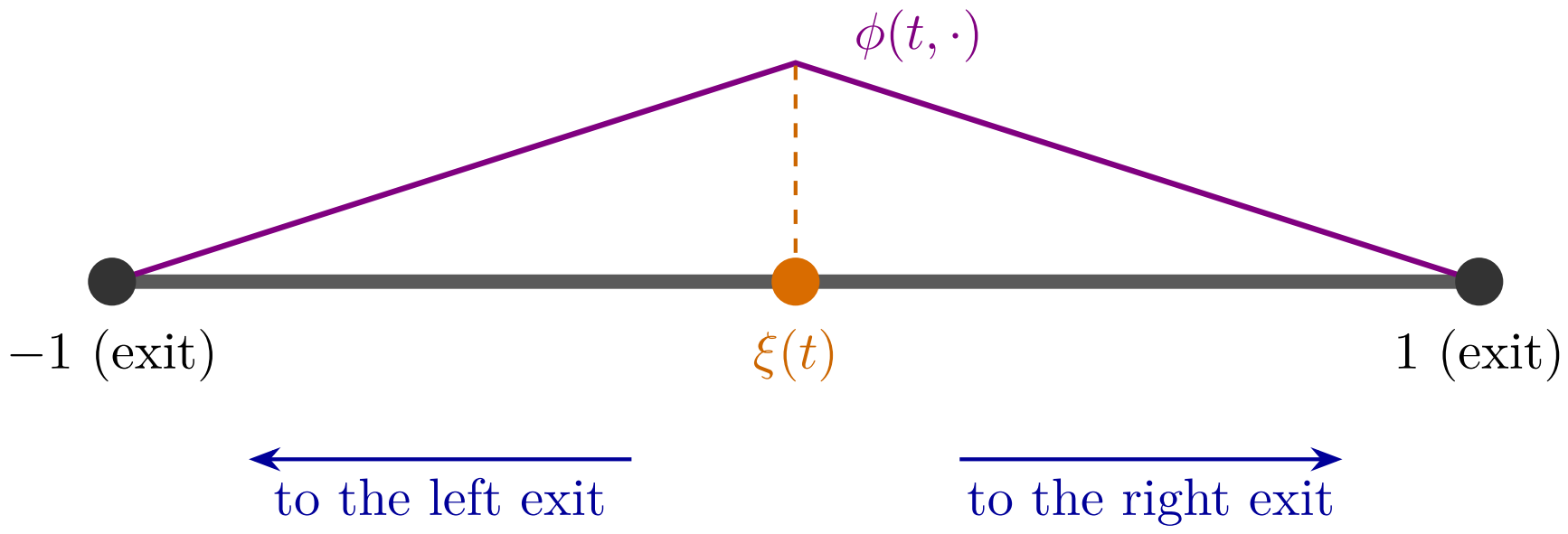
\begin{figure}[t]
\centering
\begin{tikzpicture}[scale=1.0,>=Stealth]
  \draw[line width=3pt,gray!70!black] (-5,0) -- (5,0);
  \draw[very thick,violet] (-5,0) -- (0,1.6) -- (5,0);
  \draw[dashed,thick,orange!80!black] (0,0) -- (0,1.6);
  \fill[black!80] (-5,0) circle (5pt);
  \fill[black!80] (5,0) circle (5pt);
  \fill[orange!85!black] (0,0) circle (5pt);
  \node[violet,font=\bfseries] at (0.9,1.8) {$\phi(t,\cdot)$};
  \node[below=6pt] at (-5,0) {$-1$ (exit)};
  \node[below=6pt] at (5,0) {$1$ (exit)};
  \node[below=6pt,orange!80!black] at (0,0) {$\xi(t)$};
  \draw[->,thick,blue!60!black] (-1.2,-1.3) -- (-4.0,-1.3) node[midway,below] {to the left exit};
  \draw[->,thick,blue!60!black] (1.2,-1.3) -- (4.0,-1.3) node[midway,below] {to the right exit};
\end{tikzpicture}
\caption{Tent-shaped potential in one space dimension.}
\label{fig:tent}
\end{figure}

For the original two-dimensional Hughes model, neither global existence nor uniqueness of solutions is known in general \citep{Amadori2023survey}.
In one space dimension the potential is tent-shaped (Figure~\ref{fig:tent}), and its maximum point, the turning point $\xi(t)$, splits the interval into a part walking to the left and a part walking to the right.
Even so, uniqueness is known only for the class of symmetric solutions with symmetric initial data \citep{AmadoriGoatinRosini2014} and for the well-separated class, in which the density vanishes on both sides of the turning curve \citep{Andreianov2026stability}.
This gap between the one- and two-dimensional theories motivates representing central Matsuyama, an intrinsically two-dimensional object, as a network.
If attractions and stations are nodes and the routes connecting them are edges, the tourist density on each edge can be described by the one-dimensional Hughes equation.

\subsection{Related work}

The analysis and particle approximation of the one-dimensional Hughes model have been studied by \citet{DiFrancesco2011}, \citet{AmadoriDiFrancesco2012}, \citet{ElKhatib2013}, \citet{AmadoriGoatinRosini2014}, \citet{DiFrancesco2017}, \citet{Andreianov2023}, \citet{AndreianovGirard2024}, \citet{Storbugt2024} and \citet{Andreianov2026stability}; modified two-dimensional models and numerical methods have been studied by \citet{Huang2009} and \citet{Carrillo2016}; and the field is surveyed in \citet{Amadori2023survey}.
Background on pedestrian modelling can be found in \citet{Cristiani2014}, and conservation laws on networks are treated in \citet{GaravelloPiccoli2006} and \citet{Bressan2014}.
For destination choice we use the multinomial logit model \citep{McFadden1974,BenAkivaLerman1985}.
Pedestrian route choice combined with retail demand was studied by \citet{BorgersTimmermans1986}, and agent-based models of customer behaviour on retail high streets are discussed by \citet{Torrens2023}.

\section{The Hughes model and the state of its one-dimensional theory}

\subsection{General dimension}

Let $\Omega\subset\R^d$ be the walking domain and $\Gamma\subset\partial\Omega$ the exit.
Let $\rho=\rho(t,x)\in[0,\rho_{\max}]$ be the pedestrian density, $v=v(\rho)$ a decreasing speed with $v(0)=v_{\max}$ and $v(\rho_{\max})=0$, and $q(\rho)=\rho v(\rho)$ the flux.
The Hughes model reads
\begin{equation}\label{eq:hughes}
\partial_t\rho+\nabla\cdot\bigl(\rho v(\rho)\mathbf d\bigr)=0,\qquad
\mathbf d=-\frac{\nabla\phi}{|\nabla\phi|},\qquad
|\nabla\phi|=c(\rho),\qquad \phi|_{\Gamma}=0,
\end{equation}
where $c=c(\rho)>0$ is the running cost.
At each time $t$ the eikonal equation is solved with the density $\rho(t,\cdot)$; its solution $\phi(t,x)$ is the minimal cost from $x$ to the exit, and pedestrians walk in the steepest-descent direction $\mathbf d$ of $\phi$ with speed $v(\rho)$.
There are two standard choices of the cost:
\begin{equation}\label{eq:costs}
c(\rho)=\frac{1}{v(\rho)}\quad\text{(\citealp{Hughes2002}; $\phi$ is the travel time)},\qquad
c(\rho)=1+\alpha\rho\quad\text{(affine cost, $\alpha\ge0$)}.
\end{equation}
With $v(\rho)=1-\rho$ and $\rho_{\max}=1$, the flux $q(\rho)=\rho(1-\rho)$ attains its maximum at $\rho=1/2$.
The affine cost decouples walking speed from the cost used for route choice.
With Hughes' cost, the function $v$ that determines walking speed also determines the route-choice cost, and $\phi$ is the travel time.
With the affine cost, in contrast, walking speed is described by the flux $q(\rho)=\rho v(\rho)$ and the strength with which routes avoid congestion is described separately by the coefficient $\alpha$.
In that case $\phi$ is not the travel time but the sum of the path length and $\alpha$ times the integral of the density along the path.

\subsection{One space dimension: the turning point}

Let $\Omega=(-1,1)$ with exits at both ends, so that $\phi(t,\pm1)=0$ and $|\partial_x\phi|=c(\rho)$.
The potential is tent-shaped,
\[
\phi(t,x)=\min\left\{\int_{-1}^{x}c(\rho(t,y))\,dy,\ \int_{x}^{1}c(\rho(t,y))\,dy\right\},
\]
and its maximum point, the turning point $\xi(t)$, is characterized by the condition that the costs to the two exits are equal:
\begin{equation}\label{eq:turning}
\int_{-1}^{\xi(t)}c(\rho(t,x))\,dx=\int_{\xi(t)}^{1}c(\rho(t,x))\,dx.
\end{equation}
Pedestrians at $x<\xi(t)$ walk to the left exit and those at $x>\xi(t)$ walk to the right exit.
That is, $\mathbf d=\sgn(x-\xi(t))$, and \eqref{eq:hughes} becomes the scalar conservation law
\begin{equation}\label{eq:1d}
\partial_t\rho+\partial_x\bigl[\sgn(x-\xi(t))\,q(\rho)\bigr]=0,\qquad x\in\R,\ t>0.
\end{equation}
Its flux changes sign across $x=\xi(t)$, and $\xi(t)$ is determined nonlocally through \eqref{eq:turning} by the density inside the corridor.
The initial datum is supported in $[-1,1]$ and extended by zero to all of $\R$.
Pedestrians who have left through either exit need not be considered in this corridor problem: on a network, pedestrians leaving through an exit (a node) are handled by a new equation on the next edge (Section~\ref{sec:network}).

\begin{definition}[Entropy solution; \citealp{ElKhatib2013,Amadori2023survey}]\label{def:entropy}
Let $\rho_0\in L^\infty(\R;[0,\rho_{\max}])$ vanish outside $(-1,1)$.
A function\\ $\rho\in L^\infty((0,T)\times\R;[0,\rho_{\max}])\cap C^0([0,T];L^1(\R))$ is an entropy solution of \eqref{eq:turning}--\eqref{eq:1d} with initial datum $\rho_0$ if $\xi:[0,T]\to[-1,1]$ is given by \eqref{eq:turning} (if the cost $c$ is Lipschitz continuous and bounded away from zero, $\xi$ is continuous by the time continuity of $\rho$ in $L^1$; \citealp{ElKhatib2013}), and for every nonnegative test function $\psi\in C_c^\infty([0,T)\times\R)$ and every constant $\kappa\in[0,\rho_{\max}]$,
\begin{multline}\label{eq:entropy}
\int_0^T\!\!\int_{\R}\Bigl\{|\rho-\kappa|\,\partial_t\psi+\sgn(\rho-\kappa)\sgn(x-\xi(t))\bigl[q(\rho)-q(\kappa)\bigr]\partial_x\psi\Bigr\}\,dx\,dt\\
+\int_{\R}|\rho_0-\kappa|\,\psi(0,x)\,dx+2\int_0^T q(\kappa)\,\psi(t,\xi(t))\,dt\ \ge\ 0.
\end{multline}
\end{definition}

The last term of \eqref{eq:entropy} is the interface term.
Along the turning curve the flux coefficient $\sgn(x-\xi(t))$ jumps from $-1$ to $+1$, and this term admits at $x=\xi(t)$ discontinuities that do not satisfy the usual entropy condition (non-classical shocks).
This is the fundamental difference from the LWR equation with a single exit.

\begin{definition}[Well-separated solution; \citealp{Andreianov2026stability}]\label{def:ws}
An entropy solution admitting one-sided traces along the turning curve (for example, a BV solution) is called \emph{well-separated} if these traces vanish, that is,
\begin{equation}\label{eq:ws}
\rho(t,\xi(t)^-)=\rho(t,\xi(t)^+)=0\qquad\text{for a.e. }t\in(0,T).
\end{equation}
Here $\rho(t,\xi(t)^\mp)$ denote the limits from the left and from the right (one-sided traces) at the turning point $\xi(t)$.
\end{definition}

\subsection{State of the art and open issues}

Table~\ref{tab:theory} summarizes the state of the one-dimensional theory at the time of writing, together with the assumptions under which each result holds.

First, existence for the initial value problem is broadly available: for the affine cost it holds for arbitrary bounded initial data \citep{Andreianov2023,AndreianovGirard2024}, and for more general costs it holds under comparatively weak conditions in the sense of weak solutions \citep{Storbugt2024}.
Second, uniqueness for general initial data is open.
$L^1$ stability and uniqueness are known for the well-separated class \eqref{eq:ws} with affine cost and BV data \citep{Andreianov2026stability} and for the class of solutions with symmetric initial data \citep{AmadoriGoatinRosini2014}.
Third, for the original two-dimensional model, both global existence and uniqueness are open.
Consequently, well-posedness of the one-dimensional Hughes model cannot be assumed in general.

\begin{table}[t]
\centering
\caption{State of the theory of the one-dimensional Hughes model \eqref{eq:turning}--\eqref{eq:1d} as of December 2026 (see \citealp{Amadori2023survey}). ``Affine'' means $c(\rho)=1+\alpha\rho$, $\alpha\ge0$.}
\label{tab:theory}
\small
\begin{tabular}{>{\raggedright\arraybackslash}p{3.3cm}>{\raggedright\arraybackslash}p{5.4cm}>{\raggedright\arraybackslash}p{5.2cm}}
\toprule
Setting (cost, data) & Result & Remarks\\
\midrule
Symmetric initial data & Global existence and uniqueness of entropy solutions \citep{AmadoriGoatinRosini2014} & $\xi\equiv0$; reduces to two LWR problems\\
Affine, general $L^\infty$ data & Global existence of entropy solutions \citep{Andreianov2023,AndreianovGirard2024} & Many-particle approximation, fixed-point argument; no uniqueness\\
Affine, well-separated BV solutions & $L^1$ stability and uniqueness \citep{Andreianov2026stability} & $\rho(t,\xi(t)^\pm)=0$ is essential\\
More general costs & Existence of weak solutions \citep{Storbugt2024} & Rough follow-the-leader approximation\\
Original model, $d=2$ & Global existence and uniqueness both open \citep{Amadori2023survey} & Only regularized or modified versions \citep{Carrillo2016}\\
\bottomrule
\end{tabular}
\end{table}

\section{From evacuation to tourism: a network model}\label{sec:network}

\subsection{A continuous model on a network}\label{sec:continuous}

Let $G=(V,E)$ be a graph whose nodes $v_i$ are attractions and stations and whose edges $e_{ij}$ are the routes connecting them, with lengths $L_{ij}>0$.
Each edge $e_{ij}$ is identified with the interval $[0,L_{ij}]$ through a coordinate oriented from $v_i$ to $v_j$; the walking direction is represented by the sign of the flux.
We assume that the density $\rho_{ij}(t,x)$ on each edge $e_{ij}$ satisfies the one-dimensional Hughes equation; the eikonal equation on the network can then be solved as a density-weighted shortest-path problem.
The cost of reaching node $v_j$ from node $v_i$ at time $t$ is
\begin{equation}\label{eq:netcost}
\phi_i(j,t)=\min_{\gamma:\,i\to j}\ \sum_{e_{kl}\in\gamma}\int_0^{L_{kl}}c(\rho_{kl}(t,x))\,dx.
\end{equation}
A tourist with destination $v_j$ located at position $x$ on edge $e_{kl}$ compares the cost $\int_0^{x}c(\rho_{kl})\,dy+\phi_k(j,t)$ of going back via $v_k$ with the cost $\int_x^{L_{kl}}c(\rho_{kl})\,dy+\phi_l(j,t)$ of going forward via $v_l$.
The point where the two coincide is the turning point of that edge, as in \eqref{eq:turning}.

Tourists choose a new destination at each attraction.
With attractiveness $A_j$ of $v_j$, value of time $\nu>0$, revisit penalty $\delta_{ij}\ge0$ and choice rationality $\beta>0$, the multinomial logit model \citep{McFadden1974,BenAkivaLerman1985} gives
\begin{equation}\label{eq:logit-cont}
P_{ij}(t)=\frac{\exp\bigl[\beta\bigl(A_j-\nu\phi_i(j,t)-\delta_{ij}\bigr)\bigr]}{\sum_k\exp\bigl[\beta\bigl(A_k-\nu\phi_i(k,t)-\delta_{ik}\bigr)\bigr]}.
\end{equation}
Nodes are not mere transit points but places where tourists stay.
Writing $N_i(t)$ for the number of tourists staying at $v_i$, $\overline T_i$ for the mean length of stay and $S_i(t)$ for the exogenous inflow, the balance of tourists at a node is
\begin{equation}\label{eq:node}
\frac{dN_i}{dt}=\sum_k F_{ki}(t,L_{ki}^-)-\mu_iN_i(t)+S_i(t),\qquad
F_{ij}(t,0^+)=\Pi_{ij}(t)\,\mu_iN_i(t),\qquad \mu_i=\frac{1}{\overline T_i}.
\end{equation}
Here $F_{ij}$ is the signed flux on $e_{ij}$ and $\Pi_{ij}$ is the fraction of the flow leaving $v_i$ that enters edge $e_{ij}$; it is obtained by sending the flow with destination $v_l$, in proportion to the destination probability $P_{il}$, into the first edge of a minimizing path of \eqref{eq:netcost} from $v_i$ to $v_l$ (the destination index is written $l$).

\subsection{A finite graph model}\label{sec:finite}

We represent the physical network by a graph whose edges have bounded length, replace the eikonal equation by a shortest-path problem on the graph (the graph eikonal equation of \citealp{Camilli2017}), and express tourist behaviour by a finite number of operations.
In what follows, each edge $\{i,j\}$ of a finite graph $G=(V,E)$ has a length $\ell_{ij}>0$, and each node $i\in V$ has a capacity $C_i>0$ and a shop intensity $s_i\in[0,1]$ (Section~\ref{sec:matsuyama}).
We write $i\sim j$ if $i$ and $j$ are joined by an edge.
Let $\A$ be the set of attractions, $i_a\in V$ the node at which attraction $a\in\A$ is located, $\Ent\subset V$ the set of entrances (stations) and $\X\subset V$ the set of exits.

\paragraph{State variables.}
Tourists are divided into channels characterized by the attraction they are heading for and their visit stage,
\[
\K=\{(a,r):a\in\A,\ r\in\{0,\dots,K-1\}\}\cup\{(\ex,K)\}.
\]
The last channel consists of tourists who have completed $K$ visits and are returning to a station.
The target set of channel $k=(a,r)$ is $\T_k=\{i_a\}$, and that of $(\ex,K)$ is $\T_{\ex}=\X$.
The state at step $n$ consists of walking masses $m^n_{i,k}\ge0$ ($i\in V$, $k\in\K$) and dwelling masses $z^n_{a,r}\ge0$ located at node $i_a$ ($a\in\A$, $0\le r\le K-1$).
In addition, $M^n_{\adm}$, $M^n_{\rej}$ and $M^n_{\cpl}$ denote the cumulative admitted mass at the entrances, the cumulative rejected mass at the entrances, and the cumulative completed mass, respectively.
The occupancy of node $i$ is
\begin{equation}\label{eq:occupancy}
\rho_i(m,z)=\frac{1}{C_i}\Bigl(\sum_{k\in\K}m_{i,k}+\sum_{(a,r):\,i_a=i}z_{a,r}\Bigr).
\end{equation}
The constant $\rs\in(0,1)$ is the capacity bound ($\rs=0.94$ in the experiments); Proposition~\ref{prop:wellposed} shows that the occupancy stays in $0\le\rho_i\le\rs$.
For observation we further record the number of visits $V^n_a$, the expected number of purchases $B^n_a$ and the expected revenue $\mathcal R^n_a$ at attraction $a$, and the expected number of impulse purchases $B^{\route,n}_i$ at node $i$ (all cumulative).

\paragraph{Graph eikonal equation.}
Let $c\in C([0,\rs])$ be a positive running cost; in the experiments we use the affine cost $c(\rho)=1+\alpha\rho/\rs$ with $\alpha\ge0$.
The generalized cost of edge $\{i,j\}$ is
\begin{equation}\label{eq:weight}
w_{ij}(\rho)=\ell_{ij}\,\frac{c(\rho_i)+c(\rho_j)+\beta_s(s_i+s_j)}{2\bigl[1+\gamma_s(s_i+s_j)/2\bigr]},\qquad \beta_s,\gamma_s\ge0.
\end{equation}
This is the average of the congestion costs at the two end nodes, augmented by a shopping delay $\beta_s$ and adjusted by the attractiveness $\gamma_s$ of shopping streets.
For a nonempty target set $\T\subset V$, the potential is the shortest generalized cost to $\T$,
\begin{equation}\label{eq:potential}
u^\T_i(\rho)=\min_{\gamma:\,i\to\T}\ \sum_{\{j,l\}\in\gamma}w_{jl}(\rho),\qquad i\in V
\end{equation}
(see Step~2 of the proof of Lemma~\ref{lem:eikonal} for the precise definition of a path $\gamma$ and its cost).
From a node $i\notin\T$, mass is distributed to neighbours with strictly smaller potential in proportions given by a softmax of the descent rates $g_{ij}$:
\begin{equation}\label{eq:kernel}
\pi^\T_{ij}=\frac{\exp(\kappa_R\,g_{ij})}{\sum_{l\sim i,\ g_{il}>0}\exp(\kappa_R\,g_{il})}\ \ (g_{ij}>0),\qquad \pi^\T_{ij}=0\ \ \text{(otherwise)},\qquad
g_{ij}=\frac{u^\T_i-u^\T_j}{\ell_{ij}}.
\end{equation}
Here $\kappa_R>0$ is a sharpness parameter.
For $i\in\T$ we set $\pi^\T_{ij}=0$ for all $j$.
The potentials and routing kernels are recomputed from the current occupancy every $n_{\route}$ steps and frozen in between.

\paragraph{Movement.}
Let $\lambda\in(0,1]$ be the movement rate.
The tentative flux of channel $k$ from $i$ to $j$ and the inflow demand at $j$ are
\begin{equation}\label{eq:tentative}
\widetilde F_{ij,k}=\lambda\,m_{i,k}\Bigl(1-\frac{\rho_i}{\rs}\Bigr)_+\pi^{\T_k}_{ij},\qquad
D_j=\sum_{i\sim j}\sum_{k\in\K}\widetilde F_{ij,k}.
\end{equation}
The factor $(1-\rho_i/\rs)_+$ represents slowing down due to congestion.
Inflow exceeding the remaining capacity of the receiving node is scaled down uniformly:
\begin{equation}\label{eq:projection}
F_{ij,k}=\omega_j\widetilde F_{ij,k},\qquad
\omega_j=\min\Bigl\{1,\ \frac{C_j(\rs-\rho_j)_+}{D_j}\Bigr\}\quad(\omega_j=1\text{ if }D_j=0).
\end{equation}
The conservative update adds the flux of each edge to its two end nodes with opposite signs (all right-hand sides are evaluated at the values before the update, and all nodes and channels are updated simultaneously):
\begin{equation}\label{eq:update}
m^{\mathrm{new}}_{i,k}=m_{i,k}-\sum_{j\sim i}F_{ij,k}+\sum_{j\sim i}F_{ji,k}.
\end{equation}

\paragraph{Destination choice, dwelling and purchasing.}
After a stay at attraction $a$, a tourist at stage $r\le K-2$ chooses the next attraction $b\ne a$ with logit probability
\begin{equation}\label{eq:logit}
P_{ab}=\frac{\exp\bigl\{A_b-\beta_T u^b_{i_a}-\beta_Q Q_b/(C_{i_b}\rs)\bigr\}}{\sum_{b'\ne a}\exp\bigl\{A_{b'}-\beta_T u^{b'}_{i_a}-\beta_Q Q_{b'}/(C_{i_{b'}}\rs)\bigr\}},\qquad Q_b=\sum_{r'}z_{b,r'}.
\end{equation}
Here $A_b$ is the attractiveness (determined up to an additive constant, since $P_{ab}$ is invariant under $A_b\mapsto A_b+\mathrm{const}$), $\beta_T\ge0$ is the weight of the travel cost \eqref{eq:potential}, and $\beta_Q\ge0$ is the weight of the occupancy due to tourists staying at $b$.
We write $u^b:=u^{\{i_b\}}$ for the potential to the node of attraction $b$.
Tourists at the final stage $r=K-1$ enter the exit channel.
Tourists arriving at an entrance $e\in\Ent$ choose their first attraction with $P^0_{ea}\propto\exp\{A_a-\beta_T u^a_e\}$.

Arrivals at $i_a$ in channel $(a,r)$ are converted into stays with a capture rate $\kappa_C\in[0,1]$ per step, and stays are released at the rate $\eta_a=1-e^{-1/T_a}\in(0,1)$ per step, where $T_a>0$ is a dwell-time scale.
Since mass captured in (S4) of a step can already be released in (S5) of the same step, the number of steps between capture and release follows the geometric distribution $\mathbb P(\text{delay}=j)=(1-\eta_a)^j\eta_a$ ($j\ge0$), with mean $1/\eta_a-1=1/(e^{1/T_a}-1)\approx T_a-\tfrac12$ for $T_a\gg1$.

Each captured tourist (one who starts a stay) has one purchase opportunity.
The purchase probability at attraction $a$ is
\begin{equation}\label{eq:purchase}
p_a=\sigma\bigl(\logit(p_{a,0})-\theta_C\rho_{i_a}/\rs\bigr),\qquad \sigma(z)=\frac{1}{1+e^{-z}},\qquad \theta_C\ge0.
\end{equation}
Thus congestion at an attraction lowers the purchase probability below the base probability $p_{a,0}$ (since $\theta_C\ge0$, $p_a\le p_{a,0}$).
If $\Delta V_{a,r}$ is the mass newly captured at stage $r$, the expected purchases and expected revenue increase by
\begin{equation}\label{eq:sales}
\Delta B_a=p_a\,\Delta V_{a,r},\qquad \Delta\mathcal R_a=\bar y_a\,\Delta B_a,
\end{equation}
where $\bar y_a$ is the mean unit price.
Impulse purchases along routes are computed from the inflow into each cell (node after subdivision), with base rate $p_r$ and unit price $\bar y_r$:
\begin{equation}\label{eq:impulse}
p^{\route}_i=\min\bigl\{0.35,\ p_r s_i e^{-\theta_C\rho_i/\rs}\bigr\},\qquad
\Delta B^{\route}_i=p^{\route}_i\sum_{j\sim i}\sum_k F_{ji,k}
\end{equation}
(the corresponding expected revenue is $\bar y_r\,\Delta B^{\route}_i$).
Equations \eqref{eq:logit}--\eqref{eq:impulse} are not consequences of the Hughes equation but statistical models of behavioural responses to congestion, and $p_{a,0}$, $\theta_C$, $\bar y_a$, $p_r$ are quantities to be identified from pedestrian-count and POS data (Section~\ref{sec:open}).
Congestion acts twice: through the term $\beta_QQ_b$ an attraction becomes less likely to be chosen, and through $\theta_C$ its visitors become less likely to buy.

\paragraph{Time step.}
From the state at step $n$, the state at step $n+1$ is obtained by performing the following operations in this order.
\begin{enumerate}[label=(S\arabic*),start=0,leftmargin=3em]
\item \emph{Route computation (every $n_{\route}$ steps).} Compute $\rho=\rho(m^n,z^n)$, the weights \eqref{eq:weight}, the potentials \eqref{eq:potential} for every target, and the routing kernels \eqref{eq:kernel}.
\item \emph{Exogenous inflow (for $n<n_{\mathrm{src}}$).} Here $n_{\mathrm{src}}$ is the number of steps during which inflow continues. For each entrance $e$ with demand $q_e\ge0$, admit $\delta_e=\min\{q_e,\,C_e(\rs-\rho_e)_+\}$, add $\delta_eP^0_{ea}$ to $m_{e,(a,0)}$ for each $a$, add $\delta_e$ to $M_{\adm}$, and add $q_e-\delta_e$ to $M_{\rej}$.
\item \emph{Movement.} Compute \eqref{eq:tentative}--\eqref{eq:update} for all channels. Denote the updated occupancy by $\rho'$.
\item \emph{Impulse purchases.} Add \eqref{eq:impulse}, evaluated at $\rho'$, to $B^{\route}$.
\item \emph{Capture and purchase.} For each $(a,r)$ ($0\le r\le K-1$), move $\Delta V_{a,r}=\kappa_C m_{i_a,(a,r)}$ from $m_{i_a,(a,r)}$ to $z_{a,r}$, add it to $V_a$, and add \eqref{eq:sales}, evaluated at $\rho'$, to $B_a$ and $\mathcal R_a$.
\item \emph{Release and destination choice.} Process the pairs $(a,r)$ in a fixed order (stage $r$ in the outer loop, attractions in the order listed in Section~\ref{sec:matsuyama}). Remove $\zeta=\eta_az_{a,r}$ from $z_{a,r}$; if $r\le K-2$, add $\zeta P_{ab}$ to $m_{i_a,(b,r+1)}$ for each $b\ne a$, where $P_{ab}$ is evaluated with the value of $z$ at that point of the sweep; if $r=K-1$, add $\zeta$ to $m_{i_a,(\ex,K)}$.
\item \emph{Absorption at exits.} For each $e\in\X$, add $m_{e,(\ex,K)}$ to $M_{\cpl}$ and set it to $0$.
\end{enumerate}
In the implementation each step is fully explicit and vectorized over edges, and \eqref{eq:potential} is solved by a multi-source Dijkstra algorithm \citep{Dijkstra1959}.

\section{Mathematical structure}

\subsection{Unique evolution, invariant region and mass balance}

\begin{assumption}\label{ass:main}
\leavevmode
\begin{enumerate}[label=(H\arabic*),leftmargin=3em]
\item $G$ is finite and connected; $\ell_{ij}>0$ for every edge; $C_i>0$ and $s_i\in[0,1]$ for every node; $\X\ne\emptyset$; $\beta_s,\gamma_s\ge0$.
\item $c\in C([0,\rs])$ and $c>0$ on $[0,\rs]$.
\item $\lambda\in(0,1]$, $\kappa_C\in[0,1]$, and $\eta_a\in[0,1]$ for every $a$.
\item The choice probabilities are probability distributions: $P^0_{ea}\ge0$, $\sum_aP^0_{ea}=1$, $P_{ab}\ge0$, $\sum_{b\ne a}P_{ab}=1$. This holds automatically for \eqref{eq:logit} and $P^0_{ea}\propto\exp\{A_a-\beta_Tu^a_e\}$ (provided the potentials are finite).
\item The capacity projection \eqref{eq:projection} is applied, and the same flux $F_{ij,k}$ is used on the sending and receiving sides in \eqref{eq:update}.
\item If $K\ge2$ then $|\A|\ge2$; $p_{a,0}\in(0,1)$; $\theta_C\ge0$; $\bar y_a,\bar y_r,p_r\ge0$; $q_e\ge0$; and the processing order in (S5) is fixed.
\end{enumerate}
\end{assumption}

\begin{lemma}[Graph eikonal equation]\label{lem:eikonal}
Under (H1)--(H2), for every $\rho\in[0,\rs]^V$ we have $w_{ij}(\rho)\ge\ell_{ij}\min_{[0,\rs]}c/(1+\gamma_s)>0$.
For every nonempty $\T\subset V$, the potential \eqref{eq:potential} is finite and uniquely defined, $u^\T=0$ on $\T$ and $u^\T>0$ on $V\setminus\T$, and every $i\notin\T$ has a neighbour $j$ with $u^\T_j<u^\T_i$.
Consequently $\sum_{j\sim i}\pi^\T_{ij}=1$ for $i\notin\T$ and $\sum_j\pi^\T_{ij}=0$ for $i\in\T$.
\end{lemma}

\begin{proof}
\emph{Outline.} We show, in order: (a) the edge weights have a positive lower bound independent of $\rho$ (Step~1); (b) hence the minimization over a possibly infinite set of paths reduces to a minimization over the finite set of paths without repeated nodes, and the minimum exists (Steps~2--3); (c) $u^\T$ vanishes on $\T$ and is positive outside $\T$ (Step~4); (d) the first step of a minimizing path strictly decreases the potential (Step~5); (e) the routing kernel follows from (d) (Step~6).
Throughout, fix $\rho\in[0,\rs]^V$ and a nonempty $\T\subset V$, and write $u=u^\T$, $\pi=\pi^\T$.

\emph{Step 1: uniform lower bound on edge weights.}
Set $c_{\min}:=\min_{[0,\rs]}c$.
By (H2), $c$ is continuous on the bounded closed interval $[0,\rs]$, so by the extreme value theorem its minimum is attained at some $\bar\rho\in[0,\rs]$, and since $c>0$ we have $c_{\min}=c(\bar\rho)>0$.
Fix an edge $\{i,j\}$.
Since $\rho_i,\rho_j\in[0,\rs]$, we have $c(\rho_i),c(\rho_j)\ge c_{\min}$; together with $\beta_s\ge0$ and $s_i,s_j\ge0$ from (H1), the numerator of \eqref{eq:weight} satisfies
\[
c(\rho_i)+c(\rho_j)+\beta_s(s_i+s_j)\ge 2c_{\min}.
\]
On the other hand, (H1) gives $0\le s_i+s_j\le2$ and $\gamma_s\ge0$, so the denominator satisfies
\[
2\le 2\Bigl[1+\frac{\gamma_s(s_i+s_j)}{2}\Bigr]=2+\gamma_s(s_i+s_j)\le 2(1+\gamma_s).
\]
The left inequality shows that the denominator is positive, so $w_{ij}(\rho)$ is well defined.
Bounding the numerator from below and the denominator from above and multiplying by $\ell_{ij}>0$ yields
\[
w_{ij}(\rho)\ge\ell_{ij}\frac{2c_{\min}}{2(1+\gamma_s)}=\frac{\ell_{ij}c_{\min}}{1+\gamma_s}>0,
\]
which is the first claim.
Moreover, since $G$ is finite,
\[
w_{\min}:=\min_{\{i,j\}}\frac{\ell_{ij}c_{\min}}{1+\gamma_s}>0
\]
is well defined as the minimum of finitely many positive numbers, and $w_{ij}(\rho)\ge w_{\min}$ holds for every edge, independently of $\rho$.

\emph{Step 2: paths and their costs.}
A ``path $\gamma$ from $i$ to $\T$'' in \eqref{eq:potential} is a finite sequence of nodes $\gamma=(v_0,v_1,\dots,v_L)$ ($L\ge0$) with $v_0=i$, $v_L\in\T$, and $v_{p-1}\sim v_p$ for each $p=1,\dots,L$.
We call $L$ its length (number of edges) and define its cost by
\[
W(\gamma):=\sum_{p=1}^{L}w_{v_{p-1}v_p}(\rho)
\]
(an edge traversed several times is counted with multiplicity).
For $i\in\T$ we also allow the path $\gamma=(i)$ of length $0$, with cost $0$.
Denoting by $\Gamma(i)$ the set of all paths from $i$ to $\T$, \eqref{eq:potential} means
\[
u_i=\inf_{\gamma\in\Gamma(i)}W(\gamma).
\]
Since $G$ is connected and $\T\ne\emptyset$, for any $t\in\T$ there is a path joining $i$ and $t$, so $\Gamma(i)\ne\emptyset$.
However, since a path may visit the same node any number of times, $\Gamma(i)$ is in general infinite, and it is not obvious that the infimum is attained; we prove this next.

\emph{Step 3: reduction to paths without repeated nodes; existence of a minimum.}
A path whose nodes are all distinct is called simple.
We first show that for every $\gamma\in\Gamma(i)$ there is a simple path $\gamma'\in\Gamma(i)$ with $W(\gamma')\le W(\gamma)$.
If $\gamma=(v_0,\dots,v_L)$ is not simple, there are $p<p'$ with $v_p=v_{p'}$.
Then the sequence obtained by removing the intermediate cycle,
\[
\tilde\gamma=(v_0,\dots,v_p,v_{p'+1},\dots,v_L),
\]
is also a path from $i$ to $\T$ (since $v_p=v_{p'}$ is adjacent to $v_{p'+1}$, and the endpoint is unchanged).
Each of the $p'-p$ removed edges has weight at least $w_{\min}$, so
\[
W(\tilde\gamma)=W(\gamma)-\sum_{s=p+1}^{p'}w_{v_{s-1}v_s}(\rho)\le W(\gamma)-(p'-p)\,w_{\min}<W(\gamma).
\]
This operation strictly decreases the length, so after finitely many repetitions we reach a simple path $\gamma'$ with $W(\gamma')\le W(\gamma)$.
Next, a simple path is a sequence of at most $|V|$ distinct nodes, so $\Gamma(i)$ contains only finitely many simple paths, and by the argument above this set is nonempty.
Therefore
\[
\inf_{\gamma\in\Gamma(i)}W(\gamma)=\min\{W(\gamma'):\gamma'\in\Gamma(i)\text{ simple}\},
\]
and the right-hand side, being a minimum over a nonempty finite set, is attained and finite.
Hence $u_i$ is uniquely defined as a finite real number.
Note that a path attaining the minimum (a minimizing path) need not be unique, but the minimum value $u_i$ itself is unique.

\emph{Step 4: zero on $\T$, positive outside.}
Every path has nonnegative cost, so $u_i\ge0$.
If $i\in\T$, the path of length $0$ has cost $0$, so $u_i=0$.
If $i\notin\T$, then since $v_0=i\notin\T$ and $v_L\in\T$, every $\gamma\in\Gamma(i)$ has length $L\ge1$, and by Step~1 $W(\gamma)\ge w_{\min}$.
Hence $u_i\ge w_{\min}>0$.
Thus $u$ vanishes exactly on $\T$.

\emph{Step 5: existence of a neighbour with strictly smaller potential.}
Let $i\notin\T$ and take a minimizing path $\gamma^*=(v_0,v_1,\dots,v_L)\in\Gamma(i)$, whose existence is guaranteed by Step~3.
By Step~4, $L\ge1$, so $j:=v_1$ is a neighbour of $i$.
The sequence $(v_1,\dots,v_L)$ obtained by removing the first edge of $\gamma^*$ is a path from $j$ to $\T$, so by minimality of $u_j$,
\[
u_j\le\sum_{p=2}^{L}w_{v_{p-1}v_p}(\rho)=W(\gamma^*)-w_{ij}(\rho)=u_i-w_{ij}(\rho)<u_i,
\]
where the last inequality uses $w_{ij}(\rho)>0$ from Step~1.
In particular, the descent rate admits the quantitative lower bound
\[
g_{ij}=\frac{u_i-u_j}{\ell_{ij}}\ge\frac{w_{ij}(\rho)}{\ell_{ij}}\ge\frac{c_{\min}}{1+\gamma_s}>0.
\]

\emph{Step 6: row sums of the routing kernel.}
For $i\notin\T$ set $S_i:=\{l\sim i:g_{il}>0\}$.
The node $j$ of Step~5 belongs to $S_i$, so $S_i\ne\emptyset$, and $S_i$ is finite since $G$ is finite.
Hence the denominator $Z_i:=\sum_{l\in S_i}\exp(\kappa_Rg_{il})$ of \eqref{eq:kernel} is a finite sum of positive numbers with $Z_i\ge\exp(\kappa_Rg_{ij})>0$.
Therefore $\pi_{ij}$ is well defined, with $\pi_{ij}=\exp(\kappa_Rg_{ij})/Z_i\in(0,1]$ for $j\in S_i$ and $\pi_{ij}=0$ for $j\notin S_i$.
Summing,
\[
\sum_{j\sim i}\pi_{ij}=\sum_{j\in S_i}\frac{\exp(\kappa_Rg_{ij})}{Z_i}=\frac{Z_i}{Z_i}=1.
\]
For $i\in\T$, by definition $\pi_{ij}=0$ for all $j$, so $\sum_j\pi_{ij}=0$.
In either case $\pi_{ij}\ge0$.
\end{proof}

\begin{remark}
Complementing the argument of Step~5, $u=u^\T$ satisfies
\begin{equation}\tag{$\star$}\label{eq:dp}
u_i=\min_{j\sim i}\bigl\{w_{ij}(\rho)+u_j\bigr\}\quad(i\notin\T),\qquad u_i=0\quad(i\in\T).
\end{equation}
Indeed, let $i\notin\T$.
For any neighbour $j$, prepending $i$ to a minimizing path from $j$ to $\T$ gives a path from $i$ to $\T$, so $u_i\le w_{ij}(\rho)+u_j$.
Conversely, for the first step $j=v_1$ of a minimizing path $\gamma^*$, the computation in Step~5 gives $u_i=w_{ij}(\rho)+W((v_1,\dots,v_L))\ge w_{ij}(\rho)+u_j$.
Equation \eqref{eq:dp} is the dynamic programming equation minimizing the sum of the ``cost of one step to a neighbouring node'' and the ``minimal cost from there on''; it is the graph analogue of the continuous eikonal equation $|\nabla\phi|=c(\rho)$, $\phi|_\Gamma=0$.
This is why it is called the graph eikonal equation in \citet{Camilli2017}.
\end{remark}

\begin{proposition}[Unique evolution, invariant region, mass balance]\label{prop:wellposed}
Suppose Assumption~\ref{ass:main} holds, the initial state satisfies $m^0\ge0$, $z^0\ge0$ and $0\le\rho_i(m^0,z^0)\le\rs$ for all $i$, and all counters are initially $0$.
Then the sequence of states $(m^n,z^n)_{n\ge0}$ generated by (S0)--(S6) is uniquely determined, and for all $n\ge0$:
\begin{enumerate}[label=(\roman*)]
\item $m^n_{i,k}\ge0$ and $z^n_{a,r}\ge0$ for all $i,k,a,r$;
\item $0\le\rho_i(m^n,z^n)\le\rs$ for all $i\in V$;
\item the mass balance
\begin{equation}\label{eq:massbalance}
M^n_{\adm}+M_0=\sum_{i,k}m^n_{i,k}+\sum_{a,r}z^n_{a,r}+M^n_{\cpl},\qquad
M_0=\sum_{i,k}m^0_{i,k}+\sum_{a,r}z^0_{a,r}
\end{equation}
holds; that is, apart from exogenous inflow and completed tourists, total mass is conserved.
\end{enumerate}
The counters $M^n_{\adm}$, $M^n_{\rej}$, $M^n_{\cpl}$, $V^n_a$, $B^n_a$, $\mathcal R^n_a$, $B^{\route,n}_i$ are nondecreasing in $n$ and finite.
\end{proposition}

\begin{proof}
\emph{Outline.} The map from the state at step $n$ to the state at step $n+1$ is the composition of the seven operations (S0)--(S6).
We prove by induction on $n$ the following statement $\mathrm P(n)$ for all $n\ge0$:
\begin{quote}
$\mathrm P(n)$: the states at steps $0,1,\dots,n$ are uniquely determined by (S0)--(S6), (i)--(iii) hold at each of these steps, and every counter is finite.
\end{quote}
$\mathrm P(0)$ is the hypothesis itself (for $n=0$ we have $M^0_{\adm}=M^0_{\cpl}=0$, so both sides of \eqref{eq:massbalance} equal $M_0$).
Assuming $\mathrm P(n)$, we prove $\mathrm P(n+1)$.
For this it suffices to start from the state at step $n$ and verify, for each operation (S0)--(S6) in order, that
\begin{enumerate}[label=(\alph*)]
\item the operation is well defined (every quantity appearing in it is a finite real number), and
\item (i), (ii) and (iii) still hold after the operation
\end{enumerate}
(the input of each operation is the output of the preceding one).
Below, $(m,z)$ denotes the state immediately before an operation and $\rho=\rho(m,z)$ its occupancy.

\emph{Preliminaries.}
Writing the total mass as $\Mass(m,z):=\sum_{i,k}m_{i,k}+\sum_{a,r}z_{a,r}$, (iii) reads $M^n_{\adm}+M_0=\Mass(m^n,z^n)+M^n_{\cpl}$.
We state two facts that will be used repeatedly.

(F1) \emph{Transfers within a node.}
By ``variables located at node $i$'' we mean $m_{i,k}$ ($k\in\K$) and those $z_{a,r}$ with $i_a=i$.
Suppose an operation removes an amount $\theta$ ($0\le\theta\le$ the value of the source) from one variable located at node $i$ and distributes it to several variables located at the same node $i$ in nonnegative proportions $w_1,\dots,w_p$ ($\sum_qw_q=1$).
Then the source stays nonnegative, the targets increase by nonnegative amounts, and the bracketed sum in \eqref{eq:occupancy} is unchanged; hence the occupancy of every node and the total mass $\Mass$ are unchanged.

(F2) \emph{Properties of routing kernels and potentials.}
The routing kernel $\pi^{\T_k}$ used in (S2) was computed at the most recent route-computation step $n'\le n$ from the occupancy $\rho(m^{n'},z^{n'})$.
By the induction hypothesis $\mathrm P(n)$, (ii) holds at step $n'$, so Lemma~\ref{lem:eikonal} applies: $\pi^{\T_k}_{ij}\ge0$ and $\sum_{j\sim i}\pi^{\T_k}_{ij}\in\{0,1\}$ for all $i,j,k$, and all potentials are finite.
Since these are unchanged while frozen, the same properties hold at step $n$.

\emph{Step 0: (S0) route computation.}
If $n$ is a route-computation step, then by the induction hypothesis (ii), $\rho=\rho(m^n,z^n)\in[0,\rs]^V$.
Since $c$ is defined only on $[0,\rs]$ in (H2), it is precisely this fact that gives meaning to $c(\rho_i)$ and determines the weights \eqref{eq:weight}.
Applying Lemma~\ref{lem:eikonal} to the target sets $\T_{(a,r)}=\{i_a\}$ (nonempty) and $\T_{\ex}=\X$ (nonempty by (H1)), all potentials are finite and the routing kernels have the properties in (F2).
Hence each term in $P^0_{ea}\propto\exp\{A_a-\beta_Tu^a_e\}$ is a finite positive number, and normalization gives $P^0_{ea}>0$ and $\sum_aP^0_{ea}=1$ (H4).
If $n$ is not a route-computation step, the most recently computed quantities are used as they are, as in (F2).
In either case (S0) does not change $m$, $z$ or the counters, so (i)--(iii) continue to hold.

\emph{Step 1: (S1) exogenous inflow.}
If $n\ge n_{\mathrm{src}}$, nothing is done.
If $n<n_{\mathrm{src}}$, fix an entrance $e\in\Ent$.
By (ii), $\rho_e\le\rs$, so $(\rs-\rho_e)_+=\rs-\rho_e\ge0$; together with $q_e\ge0$ (H6),
\[
0\le\delta_e=\min\{q_e,\,C_e(\rs-\rho_e)\}\le C_e(\rs-\rho_e).
\]
\begin{itemize}
\item \emph{Nonnegativity:} the amount $\delta_eP^0_{ea}$ added to $m_{e,(a,0)}$ is nonnegative, so (i) is preserved.
\item \emph{Occupancy:} the total amount added to node $e$ is $\sum_a\delta_eP^0_{ea}=\delta_e$, so
\[
\rho^{\mathrm{new}}_e=\rho_e+\frac{\delta_e}{C_e}\le\rho_e+(\rs-\rho_e)=\rs,
\]
and $\rho^{\mathrm{new}}_e\ge\rho_e\ge0$. Distinct entrances are distinct nodes, and the addition at each entrance changes only the occupancy of that node, so the operations at different entrances do not interact. Hence (ii) is preserved.
\item \emph{Mass balance:} the total mass $\Mass$ increases by $\sum_e\delta_e$, and $M_{\adm}$ increases by the same $\sum_e\delta_e$; both sides of \eqref{eq:massbalance} increase by the same amount, so the equality is preserved. The increment $q_e-\delta_e$ of $M_{\rej}$ is nonnegative and finite.
\end{itemize}

\emph{Step 2: (S2) movement.}
Let $(m,z)$ be the state after (S1) and $\rho$ its occupancy ((i)--(ii) hold by Step~1).
Equations \eqref{eq:tentative}--\eqref{eq:update} are computed from this $(m,\rho)$ and the routing kernels of (F2), and the right-hand side of \eqref{eq:update} consists of pre-update values only.

(2a) \emph{Ranges.}
$\widetilde F_{ij,k}$ in \eqref{eq:tentative} is a product of nonnegative numbers, so $\widetilde F_{ij,k}\ge0$ and hence $D_j\ge0$.
If $D_j=0$ then $\omega_j=1$; if $D_j>0$ then $C_j(\rs-\rho_j)_+/D_j\ge0$; in either case $\omega_j\in[0,1]$.
Hence $0\le F_{ij,k}=\omega_j\widetilde F_{ij,k}\le\widetilde F_{ij,k}$.

(2b) \emph{Bound on outflow.}
Fix a node $i$ and a channel $k$.
Using $\lambda\le1$ (H3), $0\le(1-\rho_i/\rs)_+\le1$ (which follows from $\rho_i\ge0$), and $\sum_{j\sim i}\pi^{\T_k}_{ij}\le1$ from (F2),
\[
\sum_{j\sim i}F_{ij,k}\le\sum_{j\sim i}\widetilde F_{ij,k}=\lambda\,m_{i,k}\Bigl(1-\frac{\rho_i}{\rs}\Bigr)_+\sum_{j\sim i}\pi^{\T_k}_{ij}\le m_{i,k}.
\]
That is, the amount leaving $i$ in one step does not exceed the mass present there.

(2c) \emph{Nonnegativity.}
The inflow terms in \eqref{eq:update} are nonnegative, so by (2b)
\[
m^{\mathrm{new}}_{i,k}\ge m_{i,k}-\sum_{j\sim i}F_{ij,k}\ge0.
\]
Since $z$ is unchanged by (S2), (i) holds.

(2d) \emph{Capacity bound.}
By \eqref{eq:projection}, the total inflow into node $j$ is $\sum_{i\sim j}\sum_kF_{ij,k}=\omega_jD_j$.
We show that this is at most $C_j(\rs-\rho_j)$.
If $D_j=0$, the left-hand side is $0$ and the right-hand side is nonnegative by (ii).
If $D_j>0$,
\[
\omega_jD_j=\min\bigl\{D_j,\,C_j(\rs-\rho_j)_+\bigr\}\le C_j(\rs-\rho_j)_+=C_j(\rs-\rho_j)
\]
(the last equality uses $\rho_j\le\rs$).
Since $z$ is unchanged, \eqref{eq:update} gives, after discarding the outflow term $-\sum F_{ji,k}\le0$,
\[
C_j\rho'_j=C_j\rho_j-\sum_{i\sim j}\sum_kF_{ji,k}+\sum_{i\sim j}\sum_kF_{ij,k}\le C_j\rho_j+C_j(\rs-\rho_j)=C_j\rs.
\]
Dividing by $C_j>0$ yields $\rho'_j\le\rs$, and $\rho'_j\ge0$ by (2c).
Hence (ii) holds.
Note that capacity is reserved without taking outflow into account: the capacity projection is designed conservatively, so that capacity is not exceeded even if the receiving node sends out no mass in the same step.

(2e) \emph{Exact conservation of mass.}
Summing \eqref{eq:update} over all nodes and channels,
\[
\sum_{i,k}m^{\mathrm{new}}_{i,k}-\sum_{i,k}m_{i,k}=-\sum_k\sum_{(i,j):\,i\sim j}F_{ij,k}+\sum_k\sum_{(i,j):\,i\sim j}F_{ji,k}.
\]
Both double sums on the right run over all ordered pairs $(i,j)$ of adjacent nodes, and interchanging the letters $i$ and $j$ in the second term turns it into the first.
Hence the right-hand side vanishes.
Here (H5) is used in an essential way: the amount subtracted at the sender $i$ and the amount added at the receiver $j$ are the same $F_{ij,k}$ (adding, say, the unprojected $\widetilde F_{ij,k}$ at the receiver would create mass).
Since $z$, $M_{\adm}$ and $M_{\cpl}$ are unchanged, (iii) is preserved.

\emph{Step 3: (S3) impulse purchases.}
The state $(m,z)$ is unchanged, so (i)--(iii) are preserved.
Since $p_r\ge0$ (H6), $s_i\ge0$ (H1) and the exponential is positive, $p^{\route}_i$ in \eqref{eq:impulse} satisfies $0\le p^{\route}_i\le0.35$.
Therefore the increment $\Delta B^{\route}_i=p^{\route}_i\sum_{j\sim i}\sum_kF_{ji,k}$ is nonnegative and at most $0.35$ times the inflow into node $i$ (in particular finite).

\emph{Step 4: (S4) capture and purchase.}
For each $(a,r)$, $\kappa_C\in[0,1]$ (H3) gives $0\le\Delta V_{a,r}=\kappa_Cm_{i_a,(a,r)}\le m_{i_a,(a,r)}$.
Moving this amount from $m_{i_a,(a,r)}$ to $z_{a,r}$ is a transfer between variables located at the same node $i_a$, so by (F1) it preserves (i), (ii) and the total mass $\Mass$, hence also (iii).
Distinct pairs $(a,r)$ involve distinct variables, so the processing order does not affect the result.
As for the counters, $p_{a,0}\in(0,1)$ by (H6), so $\logit(p_{a,0})=\log\bigl(p_{a,0}/(1-p_{a,0})\bigr)$ is a finite real number, and since $\sigma$ maps $\R$ into $(0,1)$, $p_a\in(0,1)$.
Moreover, from $\theta_C\ge0$, $\rho'_{i_a}\ge0$ and the monotonicity of $\sigma$,
\[
p_a=\sigma\bigl(\logit(p_{a,0})-\theta_C\rho'_{i_a}/\rs\bigr)\le\sigma\bigl(\logit(p_{a,0})\bigr)=p_{a,0}
\]
($\sigma$ and $\logit$ are mutually inverse).
The increments $\Delta V_{a,r}$, $p_a\Delta V_{a,r}$ and $\bar y_ap_a\Delta V_{a,r}$ of $V_a$, $B_a$ and $\mathcal R_a$ are all nonnegative and finite ($\bar y_a\ge0$).
Incidentally, the inequality $B_a/V_a<p_{a,0}$ observed in Section~\ref{sec:baseline} is explained by this inequality together with the fact that $B_a/V_a$ is a weighted average (with weights $\Delta V_{a,r}$) of the values of $p_a$ at the individual steps.

\emph{Step 5: (S5) release and destination choice.}
The pairs $(a,r)$ are processed one at a time in the fixed order of (H6), so we may regard the processing of each pair as a sub-operation and show that each sub-operation preserves (i)--(iii).
Let $(m,z)$ be the state immediately before processing $(a,r)$ ((i)--(ii) hold).
Since $\eta_a\in[0,1]$ by (H3), the released amount satisfies $0\le\zeta=\eta_az_{a,r}\le z_{a,r}$.
\begin{itemize}
\item \emph{Case $r\le K-2$:} then $K\ge2$, so $|\A|\ge2$ by (H6), and there is an attraction $b\ne a$. The exponent $A_b-\beta_Tu^b_{i_a}-\beta_QQ_b/(C_{i_b}\rs)$ in \eqref{eq:logit} is a finite real number ($u^b_{i_a}$ is finite by Step~0, $Q_b\ge0$ is finite, and $C_{i_b}\rs>0$). Hence the denominator of \eqref{eq:logit} is a finite sum of positive numbers, and $P_{ab}>0$, $\sum_{b\ne a}P_{ab}=1$. The released amount $\zeta$ is removed from $z_{a,r}$ and distributed to $m_{i_a,(b,r+1)}$ ($b\ne a$) in proportions $P_{ab}$. Both source and targets are located at node $i_a$, so by (F1) (i), (ii) and $\Mass$ are preserved.
\item \emph{Case $r=K-1$:} $\zeta$ is moved from $z_{a,r}$ to $m_{i_a,(\ex,K)}$ at the same node $i_a$, so (F1) applies likewise.
\end{itemize}
Since $P_{ab}$ depends, through $Q_b$, on the value of $z$ at that point of the sweep, changing the processing order may in general change the result.
However, the order is fixed by (H6), so (S5) as a whole is a single-valued function of the state and its result is uniquely determined.

\emph{Step 6: (S6) absorption at exits.}
For each $e\in\X$, the amount $\mu_e:=m_{e,(\ex,K)}\ge0$ is removed from node $e$ and added to $M_{\cpl}$.
The value after removal, $m_{e,(\ex,K)}=0$, is nonnegative.
The occupancy $\rho_e$ decreases by $\mu_e/C_e$, but since the remaining variables are nonnegative, $\rho_e\ge0$ still holds, and since it decreases, $\rho_e\le\rs$ still holds.
The total mass $\Mass$ decreases by $\sum_e\mu_e$ and $M_{\cpl}$ increases by the same amount, so the right-hand side $\Mass+M_{\cpl}$ of \eqref{eq:massbalance} is unchanged and the equality is preserved.

\emph{Step 7: conclusion.}
By Steps~0--6, the state at step $n+1$ is well defined from the state at step $n$ by (S0)--(S6), and (i)--(iii) hold there.
Each operation is a single-valued map determined by explicit formulas and a fixed processing order (the update in (S2) is simultaneous for all variables and the order in (S5) is fixed by (H6)), and no choices are made along the way.
Hence the state at step $n+1$ is uniquely determined and $\mathrm P(n+1)$ holds.
By induction the claim holds for all $n\ge0$.
Finally, the counters $M^n_{\adm}$, $M^n_{\rej}$, $M^n_{\cpl}$, $V^n_a$, $B^n_a$, $\mathcal R^n_a$, $B^{\route,n}_i$ are obtained from the initial value $0$ by adding finitely many nonnegative finite increments, as shown in Steps~1, 3, 4 and 6; hence they are nondecreasing in $n$ and finite.
\end{proof}

The Hughes-type cost enters this proof only through Lemma~\ref{lem:eikonal}.
Hence the invariants hold for any choice of nonnegative routing kernels with row sums $0$ or $1$ and any destination matrices satisfying (H4): the graph eikonal equation determines \emph{where} mass goes, not \emph{whether} the update is admissible.
Moreover, the only property of the movement rate used in the proof is $\lambda\le1$ in (2b); no CFL-type condition depending on cell length appears.
In particular, if $\lambda$ is replaced by edge-dependent rates $\lambda_{ij}\in(0,1]$, the estimate of (2b), $\sum_{j\sim i}\lambda_{ij}m_{i,k}(1-\rho_i/\rs)_+\pi^{\T_k}_{ij}\le m_{i,k}$, still holds, so the conclusions of Proposition~\ref{prop:wellposed} are unchanged (this is used in Section~\ref{sec:refinement}).

\subsection{Consistency with one-dimensional conservation laws}

\begin{proposition}[Reduction to the upwind scheme]\label{prop:upwind}
Let $G$ be the path graph $1-2-\dots-M$ with $\ell_{i,i+1}=1$, $C_i\equiv1$ and $s\equiv0$, with a single channel with target $\T=\{M\}$, no inflow, capture or dwelling, and an absorbing target node (mass reaching $M$ is removed from the system at the end of each step, as in (S6)).
Then $u^\T_1>u^\T_2>\dots>u^\T_M=0$, and $\pi_{i,i+1}=1$ for $i<M$.
If $m^n_i\in[0,\rs/2]$ for all $i$, the capacity projection is inactive ($\omega\equiv1$) and the movement step (S2) reads
\begin{equation}\label{eq:upwind}
m^{n+1}_i=m^n_i-\lambda q(m^n_i)+\lambda q(m^n_{i-1}),\qquad q(\rho)=\rho\Bigl(1-\frac{\rho}{\rs}\Bigr)_+,\qquad 1\le i\le M-1
\end{equation}
(with $q(m^n_0):=0$).
This is the donor-cell (upwind) scheme for $\partial_t\rho+\partial_xq(\rho)=0$ with $\Delta t/\Delta x=\lambda$.
For every $\lambda\in(0,1]$ the scheme keeps the free-flow region $[0,\rs/2]$ invariant and is monotone there.
\end{proposition}

\begin{proof}
\emph{Outline.} We first show that on a path graph the routing kernel sends everything to the right neighbour (Step~1).
Next we check that the capacity projection is inactive in the free-flow region and that (S2) coincides with \eqref{eq:upwind} (Steps~2--4).
Finally we write \eqref{eq:upwind} in terms of a two-variable function $H$, study its monotonicity (Step~5), and derive the invariance of the free-flow region $[0,\rs/2]$ from monotonicity (Step~6).
Since there is one channel, $C_i\equiv1$ and there is no dwelling mass, \eqref{eq:occupancy} gives $\rho_i=m_i$.

\emph{Step 1: potentials and routing kernel.}
On a path graph the neighbours of node $i$ are only $i-1$ (if $i\ge2$) and $i+1$ (if $i\le M-1$).
Since $s\equiv0$ and $\ell_{i,i+1}=1$, \eqref{eq:weight} becomes $w_{i,i+1}=(c(\rho_i)+c(\rho_{i+1}))/2$, which is positive by Lemma~\ref{lem:eikonal} ($\rho$ being the occupancy at the most recent route computation).
For $1\le i<M$, the only simple path from $i$ to $M$ is $(i,i+1,\dots,M)$.
Indeed, a simple path on a path graph traverses nodes with consecutive indices without repetition, so its indices are either monotonically increasing or monotonically decreasing, and to reach $M$ from $i<M$ they must increase.
Since by Step~3 of the proof of Lemma~\ref{lem:eikonal} the minimum is attained on simple paths,
\[
u_i=\sum_{l=i}^{M-1}w_{l,l+1}\quad(1\le i\le M-1),\qquad u_M=0.
\]
Hence $u_i-u_{i+1}=w_{i,i+1}>0$, and $u_1>u_2>\dots>u_M=0$.
The descent rates are
\[
g_{i,i+1}=\frac{u_i-u_{i+1}}{\ell_{i,i+1}}=w_{i,i+1}>0,\qquad g_{i,i-1}=\frac{u_i-u_{i-1}}{\ell_{i-1,i}}=-w_{i-1,i}<0,
\]
so for $1\le i\le M-1$ we have $\{l\sim i:g_{il}>0\}=\{i+1\}$, and \eqref{eq:kernel} gives $\pi_{i,i+1}=1$, $\pi_{i,i-1}=0$.
Also $\pi_{M,\cdot}=0$ since $M\in\T$.
This conclusion does not depend on the occupancy at the time the potential was computed, and hence not on the route-computation interval $n_{\route}$.

\emph{Step 2: tentative fluxes and inflow demand.}
Assume henceforth that $m_i:=m^n_i\in[0,\rs/2]$ for all $i$.
Since $m_i\le\rs/2<\rs$, we have $(1-m_i/\rs)_+=1-m_i/\rs$, and Step~1 and \eqref{eq:tentative} give, for $1\le i\le M-1$,
\[
\widetilde F_{i,i+1}=\lambda\,m_i\Bigl(1-\frac{m_i}{\rs}\Bigr)\cdot1=\lambda q(m_i),\qquad \widetilde F_{i,i-1}=0,
\]
and $\widetilde F_{M,M-1}=0$.
The inflow demand is therefore
\[
D_1=\widetilde F_{2,1}=0,\qquad D_j=\widetilde F_{j-1,j}+\widetilde F_{j+1,j}=\lambda q(m_{j-1})\quad(2\le j\le M)
\]
(for $j=M$ there is no right neighbour, so the second term is absent).

\emph{Step 3: the capacity projection is inactive.}
Completing the square on $[0,\rs]$,
\[
q(\rho)=\rho-\frac{\rho^2}{\rs}=\frac{\rs}{4}-\frac{1}{\rs}\Bigl(\rho-\frac{\rs}{2}\Bigr)^2\le\frac{\rs}{4},
\]
so $q$ attains its maximum $\rs/4$ at $\rho=\rs/2$.
Hence $\lambda\le1$ gives $D_j\le\lambda\rs/4\le\rs/4$.
On the other hand, $m_j\le\rs/2$ implies that the remaining capacity of the receiving node is $C_j(\rs-\rho_j)_+=\rs-m_j\ge\rs/2$.
Therefore, if $D_j>0$,
\[
\frac{C_j(\rs-\rho_j)_+}{D_j}\ge\frac{\rs/2}{\rs/4}=2>1,
\]
so $\omega_j=1$; if $D_j=0$, then $\omega_j=1$ by definition.
That is, $\omega\equiv1$ and $F=\widetilde F$.

\emph{Step 4: (S2) coincides with \eqref{eq:upwind}.}
In \eqref{eq:update}, the only outflow from node $i$ ($1\le i\le M-1$) is $F_{i,i+1}=\lambda q(m_i)$ to the right neighbour, and the only inflow is $F_{i-1,i}=\lambda q(m_{i-1})$ from the left neighbour (node $1$ has no left neighbour, so its inflow is $0$).
Hence for $2\le i\le M-1$,
\[
m^{n+1}_i=m^n_i-\lambda q(m^n_i)+\lambda q(m^n_{i-1}),
\]
and the same formula holds for $i=1$ under the convention $q(m^n_0):=0$.
This is \eqref{eq:upwind}.
The target node $M$ receives $\lambda q(m^n_{M-1})$, which is removed from the system by absorption, so $m^{n+1}_M=0$.

To read \eqref{eq:upwind} as a difference scheme, let the cell width be $\Delta x=\ell_{i,i+1}=1$, let $\Delta t$ be the time increment of one step, take the free-flow speed equal to $1$, and set $\lambda=\Delta t/\Delta x$.
With $F_{i+1/2}:=q(m^n_i)$, \eqref{eq:upwind} can be written as
\[
\frac{m^{n+1}_i-m^n_i}{\Delta t}+\frac{F_{i+1/2}-F_{i-1/2}}{\Delta x}=0.
\]
Since the numerical flux $F_{i+1/2}$ is given by the upstream (left) value $q(m^n_i)$ at the cell interface $i+1/2$, this is the donor-cell (upwind) scheme for $\partial_t\rho+\partial_xq(\rho)=0$.
In the free-flow region $[0,\rs/2]$ we have $q'\ge0$, i.e.\ the characteristic speed is nonnegative, so upstream is to the left and the upwinding has the correct orientation (in this case the numerical flux coincides with the Godunov flux).

\emph{Step 5: monotonicity.}
Set $H(a,b):=b-\lambda q(b)+\lambda q(a)$; then \eqref{eq:upwind} reads $m^{n+1}_i=H(m^n_{i-1},m^n_i)$ (for $i=1$ take $a=m^n_0:=0$; since $q(0)=0$ this is consistent with the convention above).
On $[0,\rs]$ we have $q'(\rho)=1-2\rho/\rs\in[-1,1]$, so
\[
\partial_bH(a,b)=1-\lambda q'(b)\ge1-\lambda\ge0\qquad(b\in[0,\rs]),
\]
while $\partial_aH(a,b)=\lambda q'(a)=\lambda(1-2a/\rs)$ is nonnegative if and only if $a\le\rs/2$ (since $\lambda>0$).
Hence $H$ is nondecreasing in each variable on $[0,\rs/2]^2$.
From this, if two states $m^n,\tilde m^n\in[0,\rs/2]^{M-1}$ satisfy $m^n\le\tilde m^n$ componentwise, then substituting each component into the nondecreasing $H$ yields $m^{n+1}\le\tilde m^{n+1}$.
This is monotonicity in the sense of \citet{CrandallMajda1980}.
Note that $\lambda\le1$ is exactly the CFL condition $\lambda\max|q'|\le1$ for the characteristic speeds $q'\in[0,1]$ on $[0,\rs/2]$.

\emph{Step 6: invariance of the free-flow region.}
Let $a,b\in[0,\rs/2]$.
Using the monotonicity of Step~5 in $a$,
\[
H(0,b)\le H(a,b)\le H(\rs/2,b).
\]
The left end satisfies, using $0\le1-b/\rs\le1$ and $\lambda\le1$,
\[
H(0,b)=b-\lambda q(b)=b\Bigl[1-\lambda\Bigl(1-\frac{b}{\rs}\Bigr)\Bigr]\ge b(1-\lambda)\ge0.
\]
The right end $h(b):=H(\rs/2,b)=b-\lambda q(b)+\lambda\rs/4$ is nondecreasing in $b$ by Step~5, so
\[
h(b)\le h(\rs/2)=\frac{\rs}{2}-\frac{\lambda\rs}{4}+\frac{\lambda\rs}{4}=\frac{\rs}{2}.
\]
Therefore $H(a,b)\in[0,\rs/2]$ (equivalently,\linebreak[3] this follows at once from $H(0,0)=0$, $H(\rs/2,\rs/2)=\rs/2$ and monotonicity in both variables).
Hence $m^{n+1}_i\in[0,\rs/2]$ for $1\le i\le M-1$, and since moreover $m^{n+1}_M=0$, the hypothesis ``$m_i\in[0,\rs/2]$ for all $i$'' also holds at step $n+1$.
By induction, if the initial datum satisfies this hypothesis, the capacity projection is never active at any subsequent step and the evolution is always given by the upwind scheme \eqref{eq:upwind}.
\end{proof}

\section{Numerical experiments}\label{sec:numerics}

For the computations in Matsuyama, the pedestrian network and shop locations are obtained from OpenStreetMap \citep{OSM2026}.
OpenStreetMap is a free geographic database edited collaboratively by users worldwide, and its data are published under the Open Database License (ODbL).
Geographic structure is described by three kinds of elements: nodes (points with latitude and longitude), ways (sequences of nodes representing roads or building outlines) and relations (relationships among them); each element carries attributes in the form of \texttt{key=value} tags.
Pedestrian-specific paths such as sidewalks and covered shopping arcades are also recorded, which makes the data well suited to our model of pedestrian movement.
We retrieve the data and convert them into a graph with the Python package OSMnx \citep{Boeing2017}.

\subsection{One-dimensional verification}\label{sec:1dtest}

Before moving to the network, we check the one-dimensional building block against the theory of Section~2 and confirm that the implementation reproduces the properties of solutions in the well-separated class.
We solve \eqref{eq:turning}--\eqref{eq:1d} on $(-1,1)$ with the affine cost $c(\rho)=1+2\rho$ and flux $q(\rho)=\rho(1-\rho)$, on a uniform grid of $N$ cells, using the Rusanov-type monotone flux
\begin{equation}\label{eq:rusanov}
F_{k+1/2}=\tfrac12\bigl(f_k+f_{k+1}\bigr)-\tfrac12\bigl(\rho_{k+1}-\rho_k\bigr),\qquad f_k=\sgn(x_k-\xi^n)\,q(\rho_k).
\end{equation}
The time step is $\Delta t/\Delta x=0.42$, within the CFL bound $\Delta t/\Delta x\le0.45$ imposed in the implementation.
The turning point $\xi^n$ is computed from \eqref{eq:turning} at each step via cumulative sums of the cost, and mass that has left through the exits is removed by resetting the density in cells outside the domain to $0$ at every step.
The initial data consist of two blocks separated by vacuum: in the symmetric case $\rho_0=0.55$ on $(-0.88,-0.56)\cup(0.56,0.88)$, and in the asymmetric case $\rho_0=0.42$ on $(-0.88,-0.56)$ and $\rho_0=0.62$ on $(0.56,0.86)$, with $\rho_0=0$ elsewhere.
Hence the turning point lies in vacuum and the trace condition \eqref{eq:ws} holds.

\begin{figure}[t]
\centering
\includegraphics[width=0.92\textwidth]{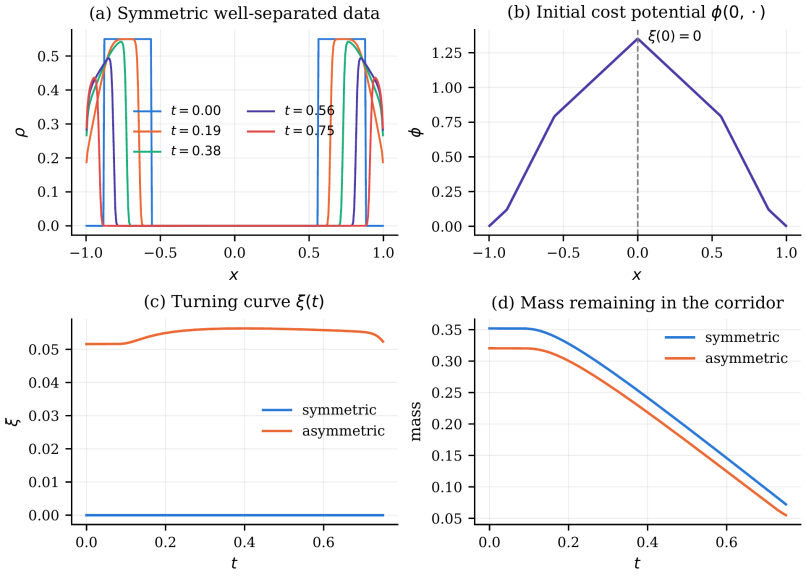}
\caption{One-dimensional well-separated test ($N=300$, $T=0.75$, $c(\rho)=1+2\rho$, $q(\rho)=\rho(1-\rho)$). (a) Density snapshots in the symmetric case; (b) tent-shaped initial potential with turning point $\xi(0)=0$; (c) turning curves $\xi(t)$ in the symmetric and asymmetric cases; (d) mass remaining in the corridor.}
\label{fig:1d}
\end{figure}

Figure~\ref{fig:1d} shows the results for $N=300$ and $T=0.75$.
In the symmetric case $\xi(t)\equiv0$ up to round-off.
In the asymmetric case $\xi(t)$ moves between $0.0516$ and $0.0563$.
In both cases the turning point stays inside the vacuum region and the trace condition \eqref{eq:ws} holds.
In a self-convergence test for the symmetric case at $T=0.28$, the $L^1$ difference between $N=100$ and $N=200$ is $1.97\times10^{-2}$ and that between $N=200$ and $N=400$ is $1.13\times10^{-2}$, giving an observed order of about $0.80$.
This is characteristic of first-order monotone schemes applied to solutions with discontinuities.

\subsection{The Matsuyama pedestrian network}\label{sec:matsuyama}

\begin{figure}[t]
\centering
\includegraphics[width=0.85\textwidth]{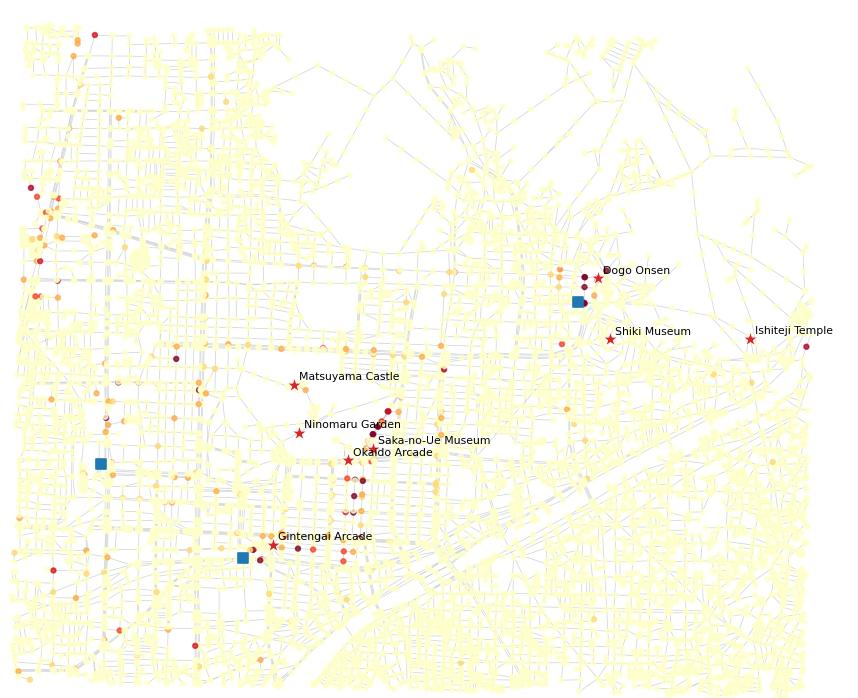}
\caption{Pedestrian network of central Matsuyama after subdivision into cells. Stars: the eight attractions; squares: the three stations (entrances and exits); node colour: shop intensity $s_i$.}
\label{fig:network}
\end{figure}

Using OSMnx 2.1.1 \citep{Boeing2017}, we obtained the pedestrian network of central Matsuyama from OpenStreetMap \citep{OSM2026} for the region $132.746$--$132.801^\circ\mathrm{E}$, $33.828$--$33.866^\circ\mathrm{N}$.
It was projected to planar coordinates, parallel edges were merged keeping the shortest, edge lengths were bounded below by $1$\,m, and the graph was reduced to its largest connected component.
Edges were subdivided into cells of length at most $175.5$\,m, yielding $|V|=10{,}896$ nodes, $15{,}372$ edges and maximum degree $8$.
Shops were taken from OpenStreetMap objects with a \texttt{shop} tag and aggregated to the nearest node with type-dependent weights (souvenirs, confectionery and department stores $1.0$; malls, variety, clothing, books and crafts $0.65$; convenience stores and supermarkets $0.25$; others $0.40$; capped at $1$ per node) to define $s_i$; $219$ nodes have $s_i>0.2$.
Eight attractions (Dogo Onsen, Matsuyama Castle, Okaido, Gintengai, Saka-no-Ue-no-Kumo Museum, Shiki Memorial Museum, Ninomaru Historic Garden and Ishiteji Temple) were each assigned to the nearest node, and three stations (JR Matsuyama Station, Matsuyama-shi Station and Dogo Onsen Station) were taken as both entrances and exits (Figure~\ref{fig:network}).
Since the cells inherit the irregular geography of the pedestrian network, cell lengths range from a few metres at dense intersections to $175.5$\,m.

\subsection{Baseline scenario}\label{sec:baseline}

The simulation uses $180$ steps, route recomputation every $5$ steps, $K=3$, $\rs=0.94$, $\lambda=0.72$, $\alpha=3$, and an inflow of $0.055$ mass units per entrance per step during the first $38$ steps, i.e.\ $6.27$ mass units in total ($627$ persons at $100$ persons per unit).

\paragraph{Checking the invariants.}
The invariants of Proposition~\ref{prop:wellposed} were checked at every step.
The aggregated walking, dwelling and completed masses are nonnegative, the occupancy never exceeds $\rs$, and the maximum of the mass residual $|M^n_{\adm}-\sum m^n-\sum z^n-M^n_{\cpl}|$ (with $M_0=0$ since the initial state is empty) over all $180$ steps is $1.0\times10^{-14}$, i.e.\ at the level of round-off.
The peak occupancy recorded after (S6) is $0.370$.
Therefore, even at station nodes, where the admitted inflow $q_e=0.055$ is added, $0.370+0.055=0.425<\rs/2=0.47$, so the computation stays within the free-flow range $[0,\rs/2]$ of Proposition~\ref{prop:upwind}.

\paragraph{Time evolution.}
The walking population peaks at step $38$, when inflow stops; the dwelling population then grows, and completions begin around step $80$.
By the end of the computation, $141.8$ persons ($22.6\%$) have completed their tour and returned to a station; the rest are still walking or dwelling.

\paragraph{Spatial distribution of purchases.}
Expected purchases are $790.2$ and expected revenue is $2.64$ million yen, obtained from $7.902$ purchases and $26{,}411$ yen in model mass units multiplied by $100$ persons per unit.
Table~\ref{tab:baseline} gives the results by attraction.
The $627$ tourists make $1{,}571.9$ visits, about $2.5$ per person.
Okaido, Gintengai and Dogo Onsen rank highest in visits, purchases and revenue, together accounting for $86.3\%$ of revenue at attractions.
At every attraction the realized purchase probability $B_a/V_a$ is below the base probability $p_{a,0}$ (e.g.\ $51.5\%$ versus $58\%$ at Okaido); this is the effect of the congestion term $\theta_C\rho_{i_a}/\rs$ in \eqref{eq:purchase}.
Impulse purchases along routes number $243.1$ ($30.8\%$).

\begin{table}[t]
\centering
\caption{Results by attraction in the baseline scenario. $B_a/V_a$ is the realized purchase probability and $p_{a,0}$ the base probability.}
\label{tab:baseline}
\small
\begin{tabular}{lrrrrr}
\toprule
Attraction & Visits & \shortstack[r]{Expected\\purchases} & \shortstack[r]{Expected\\revenue (yen)} & $B_a/V_a$ & $p_{a,0}$\\
\midrule
Okaido & 309.6 & 159.3 & 685{,}064 & 51.5\% & 58\%\\
Gintengai & 277.3 & 156.0 & 639{,}761 & 56.3\% & 60\%\\
Dogo Onsen & 236.4 & 102.0 & 367{,}085 & 43.1\% & 48\%\\
Matsuyama Castle & 208.3 & 43.7 & 113{,}743 & 21.0\% & 25\%\\
Saka-no-Ue-no-Kumo Museum & 198.4 & 31.0 & 55{,}712 & 15.6\% & 18\%\\
Ninomaru Historic Garden & 169.9 & 24.3 & 41{,}317 & 14.3\% & 16\%\\
Shiki Memorial Museum & 109.1 & 17.5 & 29{,}739 & 16.0\% & 17\%\\
Ishiteji Temple & 62.9 & 13.3 & 27{,}933 & 21.2\% & 22\%\\
\midrule
Attractions total & 1{,}571.9 & 547.1 & 1{,}960{,}354 & & \\
Impulse purchases on routes & & 243.1 & 680{,}699 & & \\
Grand total & & 790.2 & 2{,}641{,}053 & & \\
\bottomrule
\end{tabular}
\end{table}

To examine the spatial distribution of expected purchases, we assign each node to the nearest of three zones.
Then $56.3\%$ of expected purchases ($444.6$) occur in the Okaido--Gintengai shopping arcades, $26.4\%$ ($208.3$) in the Dogo Onsen--Ishiteji area, and $17.4\%$ ($137.3$) around Matsuyama Castle and the cultural facilities.
Since the shopping arcades were given the highest base purchase probabilities and the highest shop intensities, this concentration partly reflects the parameter choices.

\subsection{Sensitivity to the congestion-avoidance coefficient}\label{sec:sensitivity}

The coefficient $\alpha$ of the affine cost $c(\rho)=1+\alpha\rho/\rs$ measures how strongly tourists avoid congestion when choosing routes.
Table~\ref{tab:alpha} shows the results for $\alpha\in\{0,1,3,6\}$.
To reduce computing time, these runs use $120$ steps with route recomputation every $8$ steps, so their absolute values are not comparable with the baseline computation.
No tourists were rejected at the entrances in any run.

\begin{table}[t]
\centering
\caption{Sensitivity to $\alpha$ ($120$ steps, route recomputation every $8$ steps; other parameters as in the baseline).}
\label{tab:alpha}
\small
\begin{tabular}{r>{\centering\arraybackslash}p{2.0cm}>{\centering\arraybackslash}p{2.1cm}>{\centering\arraybackslash}p{2.1cm}>{\centering\arraybackslash}p{2.4cm}>{\centering\arraybackslash}p{2.4cm}}
\toprule
$\alpha$ & Peak occupancy & Completed (persons) & Expected purchases & Expected revenue (million yen) & Revenue per purchase (yen)\\
\midrule
0 & 0.384 & 19.6 & 525.0 & 1.742 & 3{,}318\\
1 & 0.382 & 19.7 & 518.8 & 1.724 & 3{,}323\\
3 & 0.372 & 19.4 & 504.5 & 1.681 & 3{,}332\\
6 & 0.342 & 19.0 & 483.6 & 1.615 & 3{,}340\\
\bottomrule
\end{tabular}
\end{table}

Increasing $\alpha$ from $0$ to $6$ lowers the peak occupancy from $0.384$ to $0.342$ ($-10.9\%$), while expected purchases decrease by $7.9\%$ and expected revenue by $7.3\%$.
Since $\alpha$ enters not only route choice but also destination choice \eqref{eq:logit} through the potential $u$, and since only about $3\%$ of tourists have completed their tour after $120$ steps, the mechanism behind this decrease is not evident from Table~\ref{tab:alpha} alone.
We therefore made a comparison on the synthetic network of Section~\ref{sec:refinement}, with an inflow ($285$ persons) chosen so that the peak occupancy matches that of Matsuyama, using route recomputation at every step, an extended horizon of $300$ steps, and a setting in which destination choice is evaluated with the $\alpha=0$ potential (frozen destination choice).
The effect was much weaker than in Matsuyama ($-1.0\%$ in purchases), the decrease was entirely due to impulse purchases, and it did not depend on the route-recomputation interval or the time horizon.
With destination choice frozen, the decrease shrank to $0.6\%$ and the peak occupancy no longer decreased.
Thus, on the synthetic network, stronger congestion avoidance reduces purchases by diverting pedestrians away from cells with shops, through both routes and destinations.

\subsection{Dependence on route subdivision}\label{sec:refinement}

The graph structure of our model has the following two properties.
First, tourists leave a cell with probability $\lambda$ per step regardless of the cell length (at low density, where $(1-\rho_i/\rs)_+\approx1$), so the expected number of steps needed to traverse a route cut into $H$ cells is $H/\lambda$.
Whether a $100$\,m route forms one cell or two $50$\,m cells changes its traversal time from $1.39$ to $2.78$ steps ($\lambda=0.72$).
The actual edge length $\ell_{ij}$ enters only through route choice \eqref{eq:weight}--\eqref{eq:kernel}.
Second, \eqref{eq:impulse} counts one impulse-purchase opportunity per cell, so the number of opportunities along a route grows with the number of cells.
Moreover, with $C_i\equiv1$, the total capacity of a route is proportional to the number of cells.

To confirm these properties, we ran the model on a synthetic network that requires no map retrieval: a $36\times28$ grid over the region of Section~\ref{sec:matsuyama}, with the eight attractions and three stations placed at the nearest grid nodes.
The inflow was reduced to $0.0055$ per entrance per step, one tenth of the baseline, so that the capacity projection stays inactive with peak occupancy $\le0.08$.
Each grid edge was cut into $1$, $2$ or $3$ cells, and $180$-step computations were repeated with the cost unit $h=130$\,m (the length unit in which the edge lengths $\ell_{ij}$ of \eqref{eq:weight} are measured) held fixed (Table~\ref{tab:refinement}).

\begin{table}[t]
\centering
\caption{Dependence on route subdivision on the synthetic network ($62.7$ persons admitted). Right: model with movement rates inversely proportional to edge length, $\lambda_{ij}=\min\{1,\lambda\ell_{\mathrm{ref}}/\ell_{ij}\}$ ($\ell_{\mathrm{ref}}=65$\,m), and impulse purchases proportional to the distance walked (edge-length-corrected model). The mass residual is below $2\times10^{-15}$ in all runs.}
\label{tab:refinement}
\small
\begin{tabular}{lrrrrrr}
\toprule
 & \multicolumn{3}{c}{Present model} & \multicolumn{3}{c}{Edge-length-corrected model}\\
\cmidrule(lr){2-4}\cmidrule(lr){5-7}
Maximum cell length (m) & 175.5 & 87.75 & 58.5 & 175.5 & 87.75 & 58.5\\
Cells per edge & 1 & 2 & 3 & 1 & 2 & 3\\
\midrule
Completed tourists (\%) & 99.8 & 89.0 & 54.1 & 79.6 & 81.0 & 81.3\\
Visits & 188.1 & 185.5 & 172.9 & 182.2 & 182.6 & 182.6\\
Purchases at attractions & 68.9 & 68.6 & 64.3 & 67.0 & 67.6 & 67.6\\
Impulse purchases & 80.0 & 153.7 & 212.1 & 173.6 & 173.4 & 178.1\\
Total expected purchases & 148.9 & 222.3 & 276.5 & 240.6 & 241.0 & 245.7\\
\bottomrule
\end{tabular}
\end{table}

In the present model, halving the cells reduces the fraction of tours completed within the horizon from $99.8\%$ to $89.0\%$, and with three cells per edge to $54.1\%$, because every route takes two or three times as many steps to walk.
The effect on visits is very small.
The number of cells entered grows roughly by factors of $2$ and $2.6$, and impulse purchases grow roughly in proportion, so total expected purchases increase by $49\%$ and $86\%$.
This dependence is therefore not a numerical error but a structural feature of the per-cell formulation.

The right half of the table shows the results of a model that keeps the assumptions of Proposition~\ref{prop:wellposed} and adds two modifications.
The first is a movement rate inversely proportional to edge length, $\lambda_{ij}=\min\{1,\lambda\ell_{\mathrm{ref}}/\ell_{ij}\}$; as long as cells are longer than $\lambda\ell_{\mathrm{ref}}$, a route of length $\ell$ then takes about $\ell/(\lambda\ell_{\mathrm{ref}})$ steps regardless of subdivision.
The second is to count impulse purchases along edge $\{j,i\}$ with rate $p_rs_i(\ell_{ji}/\ell_{\mathrm{ref}})e^{-\theta_C\rho_i/\rs}$, so that the expected number of events along a route is proportional to its length and inflow regardless of subdivision.
With these two changes, the variation of completion rate, visits, purchases at attractions, impulse purchases and revenue across the three subdivisions is within a few percent.

\section{Conclusions}

\subsection{Summary}

We used the Hughes model as a basis for simulating tourist circulation and souvenir purchasing.
The one-dimensional theory provides broad existence results but no general uniqueness; uniqueness is known only for the symmetric and well-separated classes, and tourist circulation is likely to fall outside these classes.
We therefore described the continuous network model of Section~\ref{sec:continuous} as a target and constructed a model extending the graph model of \citet{Camilli2017} with destination- and stage-specific populations, dwelling compartments with logit destination choice, capacity-limited admission, capacity projection at merging nodes, and observation of purchases; we proved that each time step is uniquely defined on the invariant region $0\le\rho\le\rs$ and conserves mass.
In computations on the pedestrian network of central Matsuyama, after confirming that the invariants hold up to round-off, we showed that increasing the congestion-avoidance coefficient $\alpha$ from $0$ to $6$ lowers the peak occupancy by about $11\%$, while expected purchases decrease by $7.9\%$ and expected revenue by $7.3\%$.
We further showed that the results of the model depend on how routes are subdivided into cells, and removed this dependence by an edge-length correction.

\subsection{Open problems}\label{sec:open}

\begin{description}[leftmargin=1.5em,style=nextline]
\item[Continuum limit.] Conditions under which the finite-state model converges to the network Hughes equation as the cell length tends to $0$.
\item[Congested regime.] Replacing the flux with capacity projection by a supply--demand Godunov-type flux on each edge, and simulations with inflows high enough for the capacity constraint to become active.
\item[Inverse problem.] Conditions under which attractiveness and purchase probabilities can be identified from real data, namely from a limited number of pedestrian counts and facility visit counts.
\end{description}
On the applied side, future tasks include calibration with pedestrian-count, origin--destination and POS data, simulations with shopping streets represented by sets of nodes, and the introduction of the city tram and ropeway as capacity-constrained edges.
Using the theory developed here, we have also carried out comparative simulations focusing on the geographic structures of Ehime and Akita Prefectures \citep{ShimizuDan2026}, and further developments are expected.

\section*{Acknowledgments}
This paper is based on the first author's undergraduate thesis at Matsuyama University and extends talks given at the Kushiro Workshop on Partial Differential Equations (Hokkaido University of Education, Kushiro Campus, October 2026) and at the research meeting of the Society for Tourism Informatics (Akita Performing Arts Theater ``Milhas'', November 2026).
The authors thank the organizers and the participants who took part in the discussions.

\paragraph{Use of AI tools.}
Claude (Anthropic) was used to generate code for the numerical computations, and ChatGPT (OpenAI) was used for mathematical review.
All statements in this paper were checked by the authors, who completed the manuscript.


\end{document}